\documentclass[12pt]{amsart}

\newif\ifreview
\reviewfalse

\usepackage{amsmath,amssymb,amsthm}
\usepackage{geometry}
\ifreview
\else
\fi
\usepackage{setspace}
\ifreview\fi
\usepackage{xcolor}
\usepackage{verbatim}
\usepackage{hyperref}
\hypersetup{colorlinks=true, linkcolor=blue, urlcolor=blue, citecolor=blue}

\ifreview
  \newcommand{\JC}[1]{\textcolor{red}{\textsf{[JC: #1]}}}
\else
  \newcommand{\JC}[1]{}
\fi

\usepackage[left,mathlines]{lineno}
\theoremstyle{plain}
\newtheorem{theorem}{Theorem}[section]
\newtheorem{proposition}[theorem]{Proposition}
\newtheorem{lemma}[theorem]{Lemma}
\newtheorem{corollary}[theorem]{Corollary}

\theoremstyle{definition}
\newtheorem{definition}[theorem]{Definition}
\newtheorem{example}[theorem]{Example}

\theoremstyle{remark}

\newcommand{\cI}{\mathcal{I}}
\newcommand{\cZ}{\mathcal{Z}_0}
\newcommand{\N}{\mathbb{N}}
\newcommand{\R}{\mathbb{R}}
\newcommand{\Fin}{\mathrm{Fin}}
\newcommand{\eps}{\varepsilon}

\newcommand{\Ilim}{\cI\text{-}\lim}
\newcommand{\Ilimsup}{\cI\text{-}\limsup}
\newcommand{\Iliminf}{\cI\text{-}\liminf}

\title[Two criteria for ideal convergence]%
      {A Fubini--Cauchy criterion and a monotone convergence theorem
for ideal convergence}

\author{J.~Connor}
\address{Department of Mathematics, Ohio University, Athens, OH 45701, USA}
\email{connorj@ohio.edu}
\date{September 19, 2026}

\dedicatory{For John Fridy}

\begin{document}
\ifreview\linenumbers\fi

\begin{abstract}
Let $\cI$ be a proper admissible ideal on $\N$.  Two classical criteria
for convergence, the Cauchy criterion and the monotone sequence
theorem, can each be stated as the condition that a set of pairs of
indices belongs to the Fubini product $\cI\otimes\cI$.  The first criterion, a reformulation of a theorem of Dems, uses
the symmetric set $P_{\eps}=\{(i,j)\in\N\times\N:d(x_{i},x_{j})\ge\eps\}$
of a sequence $(x_{n})$ in a complete metric space $(X,d)$, and it
characterizes $\cI$-convergence.  The second
criterion uses the one-sided set $D=\{(i,j)\in\N\times\N:i<j,\ x_{i}>x_{j}\}$ of
descents of a real-valued sequence $(x_{n})$.  We show that if
$D\in\cI\otimes\cI$ and $(x_{n})$ is $\cI$-bounded
above, then $(x_{n})$ is $\cI$-convergent to its $\cI$-limit superior.  An example shows that such a
sequence need not be monotone along any set of positive upper
density.  For real-valued sequences each criterion yields the other.
\end{abstract}

\maketitle

%% ---------------------------------------------------------------
\section{Introduction}
%% ---------------------------------------------------------------

Statistical convergence was introduced by Fast~\cite{Fast51} and
Steinhaus~\cite{Steinhaus51}.  It became an active area of research
after the often cited papers of \v{S}al\'at~\cite{Salat80} and Fridy~\cite{Fridy85}.  Kostyrko, \v{S}al\'at, and Wilczy\'nski~\cite{KSW01}
replaced the sets of density zero, that is, the statistical null
sets, by an arbitrary ideal $\cI$ on $\N$, and in this way obtained
$\cI$-convergence.  Connor~\cite{Co90,Co92} had taken the same step
earlier, replacing them by the null sets of a two-valued finitely
additive measure.  Those sets form a proper admissible ideal, and the
resulting notion is $\cI$-convergence.

The classical Cauchy criterion is symmetric in the two indices, and it
does not mention a limit.  A statistical form is due to Fridy~\cite{Fridy85}.  He called a sequence statistically Cauchy if, for each
$\eps>0$, there is an index $N$ with
$\{n:|x_{n}-x_{N}|\ge\eps\}$ of density zero.  That condition is not
symmetric, since it refers to a distinguished term of the sequence.  A
symmetric condition was given for the density ideal by Connor, Fridy,
and Kline~\cite{CFK94}.  They called a sequence statistically
pre-Cauchy if each of the sets
$P_{\eps}=\{(i,j)\in\N\times\N:|x_{i}-x_{j}|\ge\eps\}$ has
two-dimensional density zero; this condition is strictly weaker than
statistical convergence, as an example in~\cite{CFK94} shows.  If the
two-dimensional density is
replaced by the Fubini product $\cI\otimes\cI$, then the resulting
condition is exactly as strong as $\cI$-convergence.  This criterion, for $\cI$-convergence in complete metric spaces, is
due to Dems~\cite[Thm.~2, Prop.~4]{Dems05}, who stated it in the form
recorded after Definition~\ref{def:fubinicauchy}.  For real sequences a
symmetric form is already in Nuray and Ruckle~\cite{NR00}.  What
\cite{PaperA} adds is the vocabulary of the Fubini product.  We restate Dems's criterion as
Theorem~\ref{thm:cauchy} and prove it, so that the present note can
be read on its own.

This note records and analyzes a second criterion of the same kind.  In the setting of ideal convergence, the hypothesis of the
monotone sequence theorem, that a sequence of reals be nondecreasing
and bounded above, cannot be taken literally.  If $(x_{n})$
is nondecreasing and $\cI$-convergent to $L$, then $(x_{n})$ converges to
$L$ in the ordinary sense, and so the literal statement returns the
classical theorem and nothing more.  What is needed is a form of
monotonicity that ignores the sets in $\cI$, in the same way that
$\cI$-convergence ignores them.  We take it to be a Fubini condition on
the set of descents of the sequence,
\[
  D=\{(i,j)\in\N\times\N:i<j,\ x_{i}>x_{j}\},
\]
which is the set of pairs of positions at which the sequence
descends.  A sequence is nondecreasing exactly when $D$ is empty, and
we call a sequence $\cI$-nondecreasing when $D\in\cI\otimes\cI$.
Theorem~\ref{thm:mct} states that an $\cI$-nondecreasing sequence that is
$\cI$-bounded above is $\cI$-convergent to its $\cI$-limit superior.
Proposition~\ref{prop:eps} shows that, for $\cI$-bounded sequences,
the hypothesis cannot be relaxed by an $\eps$ without becoming
$\cI$-convergence itself.
Example~\ref{ex:swap} shows that, for $\Fin$ and for the density
ideal, it is strictly weaker than being nondecreasing along a set of
the dual filter.

The proof of Theorem~\ref{thm:mct} produces a limit without producing
a subsequence.  Together, Sections~\ref{sec:mct}
and~\ref{sec:passing} carry a classical relationship over to ideal
convergence.  For real-valued sequences, the $\cI$-monotone convergence
theorem and the Fubini--Cauchy criterion each yield the other, as the
monotone sequence theorem and the Cauchy criterion do for ordinary
convergence.

%% ---------------------------------------------------------------
\section{Preliminaries}\label{sec:prelim}
%% ---------------------------------------------------------------

An \emph{ideal} $\cI$ on $\N$ is a family of subsets of $\N$ closed
under subsets and finite unions.  It is \emph{admissible} if it
contains the ideal $\Fin$ of finite sets, and it is \emph{proper} if
$\N\notin\cI$.  Throughout this note, all ideals are proper and
admissible.  The \emph{dual filter} is
$\cI^{*}=\{A:\N\setminus A\in\cI\}$, and we write $S\in\cI^{+}$ when
$S\notin\cI$; such a set is called \emph{$\cI$-positive}.

Two observations will be used repeatedly: if $A\in\cI^{+}$ and
$B\in\cI$, then $A\setminus B\in\cI^{+}$, and in particular
$A\cap(i,\infty)$ is $\cI$-positive, hence nonempty, for every
$i\in\N$.  Both follow from the closure of $\cI$ under finite unions
and the presence of the finite sets in $\cI$.  The sets in $\cI^{*}$
lie in $\cI^{+}$, since $\cI$ is proper.

The \emph{Fubini product} of $\cI$ with itself is the ideal
$\cI\otimes\cI$ on $\N\times\N$ defined by
\begin{equation}\label{eq:fubini}
  S\in\cI\otimes\cI
  \iff
  \{i:S_{i}\notin\cI\}\in\cI,
  \qquad
  S_{i}=\{j:(i,j)\in S\}.
\end{equation}
Equivalently, $S\in\cI\otimes\cI$ if and only if there is a set
$E\in\cI$ such that the \emph{column} $S_{i}$ lies in $\cI$ for every
$i\notin E$.  The set $E$ is called the set of \emph{exceptional
columns}.

Let $(X,d)$ be a metric space and let $(x_{n})$ be a sequence in $X$.
Following~\cite{KSW01}, the sequence is \emph{$\cI$-convergent} to
$L\in X$ if $\{n:d(x_{n},L)\ge\eps\}\in\cI$ for every $\eps>0$, and in
this case we write $\Ilim x_{n}=L$.  The next section uses the
following definition.

\begin{definition}\label{def:fubinicauchy}
Let $(x_{n})$ be a sequence in a metric space $(X,d)$ and, for
$\eps>0$, set
\[
  P_{\eps}=\{(i,j)\in\N\times\N:d(x_{i},x_{j})\ge\eps\}.
\]
The sequence $(x_{n})$ is \emph{$\cI$-Fubini--Cauchy} if
$P_{\eps}\in\cI\otimes\cI$ for every $\eps>0$.
\end{definition}

Observe that, by \eqref{eq:fubini}, the sequence $(x_{n})$ is
$\cI$-Fubini--Cauchy if and only if, for every $\eps>0$ and every $i$ outside
a set in $\cI$, the column $\{j:d(x_{i},x_{j})\ge\eps\}$ lies in $\cI$.
Writing $E_{i}(\eps)$ for that column, the condition reads
$\{i:E_{i}(\eps)\notin\cI\}\in\cI$ for every $\eps>0$, which is
condition~(3) of Dems~\cite[Prop.~4]{Dems05}.

For real-valued sequences we use two further notions.  The sequence
$(x_{n})$ is \emph{$\cI$-bounded above} if $\{n:x_{n}>M\}\in\cI$ for
some $M\in\R$, and \emph{$\cI$-bounded} if $\{n:|x_{n}|>M\}\in\cI$ for
some $M\in\R$.

Finally, we recall the ideal that provides the examples of this note.
For $A\subseteq\N$ we write
\[
  \overline{d}(A)=\limsup_{N\to\infty}\frac{|A\cap[1,N]|}{N}
\]
for the upper asymptotic density of $A$.  The \emph{density ideal} is
the family
\[
  \cZ=\{A\subseteq\N:\overline{d}(A)=0\}
\]
of the sets of asymptotic density zero, and hence
$\cZ^{+}=\{A:\overline{d}(A)>0\}$.

%% ---------------------------------------------------------------
\section{The Fubini--Cauchy Criterion}\label{sec:cauchy}
%% ---------------------------------------------------------------

We first restate the criterion of Dems~\cite[Thm.~2, Prop.~4]{Dems05}.  For real
sequences and an arbitrary ideal, the equivalence of
$\cI$-convergence with Fridy's condition is~\cite[Prop.~3]{Co92}.  The
proof is included so that the note is self-contained.

\begin{theorem}[Dems]\label{thm:cauchy}
Let $\cI$ be a proper admissible ideal, let $(X,d)$ be a complete
metric space, and let $(x_{n})$ be a sequence in $X$.  Then $(x_{n})$
is $\cI$-convergent if and only if it is $\cI$-Fubini--Cauchy.
\end{theorem}

\begin{proof}
Suppose first that $\Ilim x_{n}=L$ and let $\eps>0$.  Put
$G=\{n:d(x_{n},L)\ge\eps/2\}$, which lies in $\cI$.  If $i\notin G$
and $d(x_{i},x_{j})\ge\eps$, then $d(x_{j},L)\ge\eps/2$, and hence
$j\in G$.  The column $(P_{\eps})_{i}$ is therefore contained in $G$ for
every $i\notin G$, and so $P_{\eps}\in\cI\otimes\cI$.

Now suppose that $(x_{n})$ is $\cI$-Fubini--Cauchy.  For each $k\ge1$
choose $E_{k}\in\cI$ such that
\[
  R_{i,k}=\{j:d(x_{i},x_{j})\ge 1/k\}\in\cI
  \qquad\text{for every } i\notin E_{k}.
\]
Since $E_{k}\in\cI$ and $\cI$ is proper, we may choose an (increasing) index
$i_{k}\notin E_{k}$.

Let $k\le m$.  The two sets $R_{i_{k},k}$ and $R_{i_{m},m}$ lie in
$\cI$, so their union does as well, and since $\cI$ is proper there
is an index $j$ outside both.  For that $j$,
\[
  d(x_{i_{k}},x_{i_{m}})
  \le d(x_{i_{k}},x_{j})+d(x_{j},x_{i_{m}})
  <\frac1k+\frac1m
  \le\frac2k .
\]
The sequence $(x_{i_{k}})_{k\ge1}$ is therefore Cauchy in the
ordinary sense, and by completeness it converges to some $L\in X$.
Letting $m\to\infty$ in the display gives $d(x_{i_{k}},L)\le 2/k$ for
every $k$.

Let $\eps>0$ and choose $k$ with $3/k<\eps$.  If $j\notin R_{i_{k},k}$,
then $d(x_{j},L)<1/k+2/k<\eps$ by the triangle inequality, so
$\{j:d(x_{j},L)\ge\eps\}\subseteq R_{i_{k},k}\in\cI$ and
$\Ilim x_{n}=L$.
\end{proof}

%% ---------------------------------------------------------------
\section{A Monotone Convergence Theorem}\label{sec:mct}
%% ---------------------------------------------------------------

We now turn to real-valued sequences.  The limit of a bounded
nondecreasing sequence is its supremum, but the supremum of the values is
not the right quantity in this setting.  A single large value on a set in
$\cI$ changes the supremum, without changing the value of the
$\cI$-limit (should it exist).  The supremum that ignores the sets in
$\cI$ is the $\cI$-limit superior, which we now recall.

\begin{definition}\label{def:limsup}
Let $(x_{n})$ be a real-valued sequence and set
\[
  B=\{b\in\R:\{n:x_{n}>b\}\in\cI^{+}\},
  \qquad
  A=\{a\in\R:\{n:x_{n}<a\}\in\cI^{+}\}.
\]
The \emph{$\cI$-limit superior} of $(x_{n})$ is $\sup B$ if
$B\ne\emptyset$ and is $-\infty$ otherwise, and it is written
$\Ilimsup x_{n}$.  The \emph{$\cI$-limit inferior} of $(x_{n})$ is
$\inf A$ if $A\ne\emptyset$ and is $+\infty$ otherwise, and it is
written $\Iliminf x_{n}$.
\end{definition}

Fridy and Orhan~\cite{FridyOrhan97} introduced these quantities for
$\cZ$, and Demirci~\cite{Demirci01} introduced them for an arbitrary
ideal.  Throughout the rest of the note we abbreviate
\[
  \beta=\Ilimsup x_{n},
  \qquad
  \alpha=\Iliminf x_{n}.
\]

We record the properties of $\alpha$ and $\beta$ that we will use.
Observe that
\begin{equation}\label{eq:beta}
  \{n:x_{n}>b\}\in\cI \quad\text{for every } b>\beta,
  \qquad
  \{n:x_{n}>b\}\in\cI^{+} \quad\text{for every } b<\beta
\end{equation}
and, in the same way,
\begin{equation}\label{eq:alpha}
  \{n:x_{n}<a\}\in\cI \quad\text{for every } a<\alpha,
  \qquad
  \{n:x_{n}<a\}\in\cI^{+} \quad\text{for every } a>\alpha .
\end{equation}
Also, $(x_{n})$ is $\cI$-bounded above if and only if
$\beta<+\infty$.  Finally, $\alpha\le\beta$; this is~\cite[Thm.~3]{Demirci01}.

\begin{definition}\label{def:increasing}
Let $(x_{n})$ be a real-valued sequence.  Its \emph{descent set} is
\[
  D=\{(i,j)\in\N\times\N:i<j,\ x_{i}>x_{j}\},
\]
and the sequence is \emph{$\cI$-nondecreasing} if $D\in\cI\otimes\cI$.
\end{definition}
By \eqref{eq:fubini}, the sequence is $\cI$-nondecreasing if and only if
there is a set $E\in\cI$ such that
\[
  D_{i}=\{j>i:x_{j}<x_{i}\}\in\cI
  \qquad\text{for every } i\notin E .
\]
In other words, if we take any index $i$ outside a set of $\cI$, then
the set of indices $j>i$ for which $x_{j}<x_{i}$ belongs to $\cI$.  Filip\'ow, Mro\.zek, Rec\l aw, and Szuca~\cite[p.~303]{FMRS11} use
the same name for the stronger condition that $D_{i}\in\cI$ for every
$i$.  A
nondecreasing sequence has $D=\emptyset$.  A sequence that is
nondecreasing along a set $C\in\cI^{*}$ has all of its
columns $D_{i}$, for $i\in C$, contained in $\N\setminus C\in\cI$.  Both
kinds of sequence are therefore $\cI$-nondecreasing.  \v{S}al\'at, Tripathy, and Ziman~\cite[Def.~3.1, Cor.~3.3]{STZ04} call
a sequence of the second kind $\cI$-monotonic, and show that it is
$\cI$-convergent if and only if it is $\cI$-bounded.

\begin{theorem}[$\cI$-monotone convergence]\label{thm:mct}
Let $\cI$ be a proper admissible ideal and let $(x_{n})$ be an
$\cI$-nondecreasing sequence of real numbers.
\begin{enumerate}
\item[\rm(i)] If $(x_{n})$ is $\cI$-bounded above, then
      $(x_{n})$ is $\cI$-convergent to $\Ilimsup x_{n}$.
\item[\rm(ii)] If $(x_{n})$ is not $\cI$-bounded above, then
      $\{n:x_{n}<M\}\in\cI$ for every $M\in\R$.
\end{enumerate}
\end{theorem}

\begin{proof}
Fix $E\in\cI$ such that $D_{i}\in\cI$ for every $i\notin E$.

We first prove (ii).  Assume that $\{n:x_{n}>M\}\in\cI^{+}$ for every
$M$, and suppose, seeking a contradiction, that
$A_{0}=\{n:x_{n}<M_{0}\}$ is $\cI$-positive for some $M_{0}$.  The set
$B_{0}=\{n:x_{n}>M_{0}\}$ is $\cI$-positive, so $B_{0}\setminus E$ is
$\cI$-positive, and we may choose $i\in B_{0}\setminus E$.  If $j\in A_{0}$ and $j>i$, then
$x_{j}<M_{0}<x_{i}$, and hence $j\in D_{i}$.  It follows that
$D_{i}\supseteq A_{0}\cap(i,\infty)$, which is $\cI$-positive.  This
contradicts $D_{i}\in\cI$, and so (ii) follows.

We now prove (i).  Let $\alpha=\Iliminf x_{n}$ and
$\beta=\Ilimsup x_{n}$.

We first check that $\beta$ is a real number.  Since $(x_{n})$ is
$\cI$-bounded above we have $\beta<+\infty$, so it remains to rule out
$\beta=-\infty$.  Suppose that $\beta=-\infty$.  Since $E\in\cI$ and
$\cI$ is proper, we may choose an index $i\notin E$.  Pick $b<x_{i}$.
Then $\{n:x_{n}>b\}\in\cI$ by \eqref{eq:beta}, so its
complement $\{n:x_{n}\le b\}$ lies in $\cI^{*}$ and is therefore
$\cI$-positive.  The set $\{n>i:x_{n}\le b\}$ is $\cI$-positive as
well.  Every index $n$ in
that set satisfies $x_{n}\le b<x_{i}$, and hence lies in $D_{i}$.
This contradicts $D_{i}\in\cI$.  Therefore $\beta\in\R$.

Next we show that $\alpha=\beta$.  We know that $\alpha\le\beta$, so
suppose that $\alpha<\beta$ and choose $a$ and $b$ with
$\alpha<a<b<\beta$.  Then $A_{1}=\{n:x_{n}<a\}$ is $\cI$-positive by
\eqref{eq:alpha}, and $B_{1}=\{n:x_{n}>b\}$ is $\cI$-positive by
\eqref{eq:beta}.  As above, choose $i\in B_{1}\setminus E$.  If
$j\in A_{1}$ and $j>i$, then $x_{j}<a<b<x_{i}$, and hence
$D_{i}\supseteq A_{1}\cap(i,\infty)$, which is $\cI$-positive.  This
again contradicts $D_{i}\in\cI$.  Therefore $\alpha=\beta$.

Finally, let $\eps>0$.  Since $\beta+\eps/2>\beta$, \eqref{eq:beta}
gives
\[
  \{n:x_{n}\ge\beta+\eps\}\subseteq\{n:x_{n}>\beta+\eps/2\}\in\cI .
\]
Since $\beta-\eps/2<\alpha$, \eqref{eq:alpha} gives
\[
  \{n:x_{n}\le\beta-\eps\}\subseteq\{n:x_{n}<\beta-\eps/2\}\in\cI .
\]
The union of these two sets lies in $\cI$ and contains
$\{n:|x_{n}-\beta|\ge\eps\}$, and hence $\Ilim x_{n}=\beta$.
\end{proof}

Fridy gave a statistical form of the monotone sequence theorem in~\cite[Prop.~3]{Fridy93}.  The set used there is, in our notation,
$K=\{k:x_{k}\le x_{k+1}\}$.  The appeal to~\cite[Thm.~1]{Fridy85} on which it rests needs some set of density one along which the sequence is nondecreasing.  Along $K$ the sequence need not be nondecreasing, but along
$H=\{k:x_{k}\le x_{j}\text{ for every }j>k\}$ it always is.  The sequence of Example~4 of the same
paper is bounded and has $\N\setminus K\in\cZ$, and it is not
statistically convergent.  With $H$ in place of $K$, Fridy's
proposition is the following special case of Theorem~\ref{thm:mct}, in
which the columns of the descent set are empty outside a set of $\cZ$.  Its
hypotheses give $H$ density one, and the sequence is nondecreasing
along $H$, so it also follows from~\cite[Cor.~3.3]{STZ04}.

\begin{corollary}[Fridy]\label{cor:fridy}
Let $(x_{n})$ be a real-valued sequence and let
\[
  H=\{k:x_{k}\le x_{j}\ \text{ for every } j>k\}.
\]
If $\N\setminus H\in\cZ$ and $(x_{n})$ is bounded on $H$, then
$(x_{n})$ is statistically convergent, that is, $\cZ$-convergent, and
its limit is its $\cZ$-limit superior.
\end{corollary}

\begin{proof}
If $k\in H$, then $D_{k}=\emptyset$.  Hence
$\{k:D_{k}\notin\cZ\}\subseteq\N\setminus H\in\cZ$, and so $(x_{n})$
is $\cZ$-nondecreasing.  The sequence is bounded on $H$ and
$\N\setminus H\in\cZ$, so it is $\cZ$-bounded above.
Theorem~\ref{thm:mct}(i) applies.
\end{proof}

We close this section with an example, for $\Fin$ and for $\cZ$, of
an $\cI$-nondecreasing sequence that is monotone along no set of
positive upper density.

\begin{example}\label{ex:swap}
Let $a_{n}=1-1/n$ and partition $\N$ into consecutive blocks
$J_{1},J_{2},\dots$, where $J_{m}$ has $m$ members.  Let $(x_{n})$ be
the sequence obtained from $(a_{n})$ by reversing the order of the
terms within each block, so that $(x_{n})$ begins
\[
  0\ \bigm|\ \tfrac23,\,\tfrac12\ \bigm|\
  \tfrac56,\,\tfrac45,\,\tfrac34\ \bigm|\
  \tfrac{9}{10},\,\tfrac89,\,\tfrac78,\,\tfrac67\ \bigm|\ \cdots .
\]
Since $(a_{n})$ is increasing and the blocks are consecutive,
$(x_{n})$ is strictly decreasing on each block, and every value
carried by $J_{m+1}$ exceeds every value carried by $J_{m}$.  Hence
$D_{i}=\{j\in J_{m}:j>i\}$ for $i\in J_{m}$, a set with fewer than
$m$ members.  All columns are finite, and so
$D\in\Fin\otimes\Fin\subseteq\cI\otimes\cI$ for every admissible
ideal $\cI$.  The sequence is $\cI$-bounded above, and
Theorem~\ref{thm:mct} gives $\Ilim x_{n}=\Ilimsup x_{n}=1$, as
$x_{n}\to1$.

Now let $S$ be an infinite set along which $(x_{n})$ is monotone.  It
is not nonincreasing along $S$, since $S$ contains indices $i<j$ lying in
different blocks, and then $x_{i}<x_{j}$.  It is therefore
nondecreasing along $S$, and so $S$ meets each block at most once.
The block $J_{M}$ begins at position $M(M-1)/2+1$, and hence
\[
  \frac{|S\cap[1,n]|}{n}<\frac{M}{M(M-1)/2}=\frac{2}{M-1}
  \qquad(n\in J_{M},\ M\ge2),
\]
which gives $\overline{d}(S)=0$.  A finite such set lies in $\cZ$ in any
case.  The sequence is $\cI$-nondecreasing for
every admissible ideal, and yet every set along which it is monotone
lies in $\cZ$.  In particular no such set belongs to $\Fin^{*}$ or to
$\cZ^{*}$.
\end{example}

%% ---------------------------------------------------------------
\section{The Fubini--Cauchy Criterion, Revisited}\label{sec:revisited}
%% ---------------------------------------------------------------

The hypothesis of Theorem~\ref{thm:mct} is not simply
$\cI$-convergence restated.  The sequence
$x_{n}=(-1)^{n}/n$ converges, and hence it $\cI$-converges, but for
each even $i$ the column $D_{i}$ of the descent set $D$ contains every
odd $j>i$.  The even
indices form an $\cI$-positive set for $\cI=\Fin$ and for $\cI=\cZ$,
and so this sequence is not $\cI$-nondecreasing.  If the descent set is
relaxed by an $\eps$, however, then the condition becomes equivalent
to $\cI$-convergence.  For a real-valued sequence $(x_{n})$ and
$\eps>0$ put
\[
  D_{\eps}=\{(i,j)\in\N\times\N:i<j,\ x_{i}\ge x_{j}+\eps\},
\]
so that $D_{\eps}\subseteq D$ for every $\eps>0$ and
$D=\bigcup_{\eps>0}D_{\eps}$.

\begin{proposition}\label{prop:eps}
Let $(x_{n})$ be an $\cI$-bounded real-valued sequence.  Then
$(x_{n})$ is $\cI$-convergent if and only if
$D_{\eps}\in\cI\otimes\cI$ for every $\eps>0$.
\end{proposition}

\begin{proof}
Suppose that $\Ilim x_{n}=L$ and let $\eps>0$.  By
Theorem~\ref{thm:cauchy} we have $P_{\eps}\in\cI\otimes\cI$.  Since
$D_{\eps}\subseteq P_{\eps}$, and since $\cI\otimes\cI$ is closed
under subsets, we have $D_{\eps}\in\cI\otimes\cI$.

Conversely, suppose that $D_{\eps}\in\cI\otimes\cI$ for all
$\eps>0$.  Let $\alpha=\Iliminf x_{n}$ and
$\beta=\Ilimsup x_{n}$.  Both are finite, since the sequence is
$\cI$-bounded.  Suppose that $\alpha<\beta$, choose $a$ and $b$ with
$\alpha<a<b<\beta$, and choose $\eps>0$ with $b-a>\eps$.  Fix
$E\in\cI$ such that $(D_{\eps})_{i}\in\cI$ for every $i\notin E$.  As
in the proof of Theorem~\ref{thm:mct}(i), the sets
$A_{1}=\{n:x_{n}<a\}$ and $B_{1}=\{n:x_{n}>b\}$ are $\cI$-positive,
and we may choose $i\in B_{1}\setminus E$.  If $j\in A_{1}$ and $j>i$,
then $x_{i}>b>a+\eps>x_{j}+\eps$, and hence $j\in(D_{\eps})_{i}$.  It
follows that $(D_{\eps})_{i}\supseteq A_{1}\cap(i,\infty)$, which is
$\cI$-positive, and this contradicts $(D_{\eps})_{i}\in\cI$.  Hence
$\alpha=\beta$, and the last paragraph of the proof of
Theorem~\ref{thm:mct} gives $\Ilim x_{n}=\beta$.
\end{proof}

%% ---------------------------------------------------------------
\section{Passing Between the Two Criteria}\label{sec:passing}
%% ---------------------------------------------------------------

In an introductory course the monotone sequence theorem and the
Cauchy criterion can be proved from one another.  In this section we establish the
same passage, in each direction, between the Fubini--Cauchy criterion
(Theorem~\ref{thm:cauchy}) and the $\cI$-monotone convergence theorem
(Theorem~\ref{thm:mct}), for real-valued sequences.

Classically, the passage from the monotone sequence theorem to the
Cauchy criterion goes through the Bolzano--Weierstrass theorem.
One approach to the classical Bolzano--Weierstrass theorem, often
credited to Kaplansky, extracts a monotone subsequence and applies the
monotone sequence theorem to it.  Over an ideal that subsequence may
be supported by a set in $\cI$, and its limit need not be the
$\cI$-limit of the sequence.  Fridy~\cite[Example~4]{Fridy93} gives a
bounded sequence none of whose convergent subsequences is supported by
a set of positive upper density, and Example~\ref{ex:swap} gives one satisfying the hypotheses
of Theorem~\ref{thm:mct} that is monotone along no such set.  Filip\'ow, Mro\.zek, Rec\l aw, and
Szuca~\cite[Thm.~4.3]{FMRS11} characterize the ideals over which this
approach succeeds.

Less is needed than a convergent subsequence.  Following Fridy~\cite{Fridy93} and Kostyrko, \v{S}al\'at, and Wilczy\'nski~\cite{KSW01}, we call $L$ an \emph{$\cI$-cluster point} of $(x_{n})$
if $\{n:d(x_{n},L)<\eps\}\in\cI^{+}$ for every $\eps>0$.  A subsequence converging to $L$ along an $\cI$-positive set produces
such an $L$.  The condition defining an $\cI$-cluster point asks less,
since it lets the
$\cI$-positive set depend on $\eps$, and Fridy's example and Proposition~\ref{prop:cluster} show that a
$\cZ$-cluster point need not arise in that way.  The next lemma is where the $\cI$-Fubini--Cauchy condition does its main
work, and it asks of that condition a single index for each $\eps$.

\begin{lemma}\label{lem:cluster}
Let $(x_{n})$ be an $\cI$-Fubini--Cauchy sequence in a metric space and let
$L$ be an $\cI$-cluster point of $(x_{n})$.  Then $\Ilim x_{n}=L$.
\end{lemma}

\begin{proof}
Let $\eps>0$ and fix a set $E\in\cI$ of exceptional columns for
$P_{\eps}$, so that $(P_{\eps})_{i}\in\cI$ whenever $i\notin E$.  The
set $C=\{i:d(x_{i},L)<\eps\}$ is $\cI$-positive, so we may fix an
index $i\in C\setminus E$.  If $d(x_{n},L)\ge2\eps$, then
$d(x_{n},x_{i})\ge d(x_{n},L)-d(x_{i},L)>\eps$, and hence
$\{n:d(x_{n},L)\ge2\eps\}\subseteq(P_{\eps})_{i}\in\cI$.
As $\eps>0$ was arbitrary, $\Ilim x_{n}=L$.
\end{proof}

An $\cI$-cluster point is produced by the nested interval argument,
and it is here that the $\cI$-monotone convergence theorem enters.

\begin{proposition}\label{prop:cluster}
Every $\cI$-bounded real-valued sequence has an $\cI$-cluster point.
\end{proposition}

\begin{proof}
Take $M$ with $\{n:|x_{n}|>M\}\in\cI$ and put $[a_{0},b_{0}]=[-M,M]$.
Then $G_{0}=\{n:x_{n}\in[a_{0},b_{0}]\}$ is $\cI$-positive, since
otherwise $\N$ would be the union of two members of $\cI$.  Suppose
that $[a_{k},b_{k}]$ has been chosen and that
$G_{k}=\{n:x_{n}\in[a_{k},b_{k}]\}$ is $\cI$-positive.  The two halves
of $[a_{k},b_{k}]$ carry index sets whose union is $G_{k}$, and $\cI$
is closed under finite unions, so at least one of them is
$\cI$-positive.  Let $[a_{k+1},b_{k+1}]$ be such a half, and let it be
the left one if both qualify.  Then $a_{k+1}$ is either $a_{k}$ or the
midpoint of $[a_{k},b_{k}]$, so the sequence $(a_{k})$ is
nondecreasing and is bounded above by $M$.  Its descent set, formed
from $(a_{k})$ and not from $(x_{n})$, is empty, so
Theorem~\ref{thm:mct} applies to $(a_{k})$, and we write $L$ for its
$\cI$-limit.  If $a_{k}>L$ for some $k$, then $a_{j}>L$ for every
$j\ge k$, and the cofinite set $\{j:|a_{j}-L|\ge a_{k}-L\}$ is
$\cI$-positive, against $\cI$-convergence.  So $a_{k}\le L$.  The
intervals are nested, so $b_{k}\ge a_{j}$ for every $j$, and the same
argument gives $L\le b_{k}$.  Now let $\eps>0$ and choose $k$
with $b_{k}-a_{k}=2M\cdot2^{-k}<\eps$.  Then
$[a_{k},b_{k}]\subseteq(L-\eps,L+\eps)$, and therefore
$\{n:|x_{n}-L|<\eps\}\supseteq G_{k}\in\cI^{+}$.
\end{proof}

The proposition is known, and in greater generality; see Leonetti
and Maccheroni~\cite[Lem.~3.1(vi)]{LM19}.  Das~\cite[Thm.~6]{Das12}
shows that the $\cI$-cluster points meet every compact set whose
preimage is $\cI$-positive, in any topological space, and Di
Maio and Ko\v{c}inac~\cite[Thm.~2.14]{DMK08} have the same for $\cZ$.
Fridy~\cite[Thm.~3]{Fridy93}
reduces $\cZ$ to the classical Bolzano--Weierstrass theorem.  The
argument here is instead a typical nested interval argument,
with $\cI$ in place of $\Fin$, and the only appeal to completeness is
through Theorem~\ref{thm:mct}.  No
subsequence has been extracted, and this is the point of the
construction: the set of indices $n_{1}<n_{2}<\cdots$ with
$x_{n_{k}}\in[a_{k},b_{k}]$ may lie in $\cI$, where the
$\cI$-Fubini--Cauchy condition says nothing.  The construction keeps
instead the $\cI$-positive sets $G_{k}$, which is all that
Lemma~\ref{lem:cluster} needs.

\begin{theorem}\label{thm:passage}
Let $\cI$ be a proper admissible ideal.  For real-valued sequences, the
Fubini--Cauchy criterion (Theorem~\ref{thm:cauchy}) and the
$\cI$-monotone convergence theorem (Theorem~\ref{thm:mct}) are
equivalent.
\end{theorem}

\begin{proof}[Proof that Theorem~\ref{thm:cauchy} yields Theorem~\ref{thm:mct}]
Theorem~\ref{thm:mct}(ii) was proved in Section~\ref{sec:mct} without
Theorem~\ref{thm:cauchy}, so it remains to prove part~(i).
Let $(x_{n})$ be $\cI$-nondecreasing and $\cI$-bounded
above, and fix $E\in\cI$ with $D_{i}\in\cI$ for every $i\notin E$.
For $i\notin E$ we have
$\{n:x_{n}<x_{i}\}\subseteq\{1,\dots,i\}\cup D_{i}\in\cI$, so the
sequence is $\cI$-bounded.  Fix $M$ with $\{n:|x_{n}|\ge M\}\in\cI$,
let $\eps>0$, and divide $[-M,M)$ into finitely many half-open
intervals of length less than $\eps/2$.  Since $\cI$ is proper and closed under finite
unions, at least one of them has $\cI$-positive preimage.  Let $J$ be
the highest such interval.  Then $\{n:x_{n}>\sup J\}\in\cI$.  Since
$E\in\cI$, we may fix $i\notin E$ with $x_{i}\in J$.
Put $W=\{n:x_{n}<x_{i}\}\cup\{n:x_{n}>\sup J\}$, a set in $\cI$.  The
hypothesis on $D_{i}$ is used again here, and this leaves $J$ as the only
interval of the subdivision with $\cI$-positive preimage.
Every $n\notin W$ satisfies $x_{i}\le x_{n}\le\sup J$, and hence
$|x_{n}-x_{i}|<\eps/2$.  For such $n$ the column $(P_{\eps})_{n}$ is
contained in $\{j:|x_{j}-x_{i}|\ge\eps/2\}$, which is contained in
$W$, and so $P_{\eps}\in\cI\otimes\cI$.
Theorem~\ref{thm:cauchy} now gives $\Ilim x_{n}=L$ for some $L$, and
$L=\beta$ by \eqref{eq:beta}, since $\{n:x_{n}>L-\eps\}\in\cI^{*}$ and
$\{n:x_{n}>L+\eps\}\in\cI$ for every $\eps>0$.
\end{proof}

\begin{proof}[Proof that Theorem~\ref{thm:mct} yields Theorem~\ref{thm:cauchy}]
The forward direction of Theorem~\ref{thm:cauchy} was proved in
Section~\ref{sec:cauchy} without completeness, so it remains to show
that an $\cI$-Fubini--Cauchy real-valued sequence $(x_{n})$ is
$\cI$-convergent.  Since $P_{1}\in\cI\otimes\cI$ and $\cI$ is proper, we
may fix an index $i$ with $(P_{1})_{i}\in\cI$.  Then
$\{n:|x_{n}|>|x_{i}|+1\}\subseteq(P_{1})_{i}$, so that $(x_{n})$ is
$\cI$-bounded.  Proposition~\ref{prop:cluster}, whose proof used
Theorem~\ref{thm:mct} and not Theorem~\ref{thm:cauchy}, gives an
$\cI$-cluster point, and Lemma~\ref{lem:cluster} gives
$\cI$-convergence.
\end{proof}

For real-valued sequences, then, the classical route is available,
with the bisection in place of the extraction.  The ideal enters only in the choice of
which half of each interval to keep.  It is a
pleasure to record this in a note for John Fridy, whose statistical
analogues of the completeness theorems are its starting point.
\subsection*{Acknowledgement}
The author thanks Paolo Leonetti for reading the note and suggesting
improvements.  The note was prepared with the assistance of Claude, an AI assistant
made by Anthropic.  The author reviewed and verified all mathematical
content and takes full responsibility for it.

\end{document}